\documentclass{amsart}

\usepackage{amsmath,amssymb,amsthm,amsfonts,mathrsfs}
\usepackage{graphicx,epsfig,xcolor,float}
\usepackage[utf8]{inputenc} 
\usepackage{hyperref}
\usepackage{amssymb}
\usepackage{caption}
\usepackage{subcaption}

\calclayout

\def\R{\mathbb R}

\def\C{\mathbb C}
\DeclareMathOperator{\scal}{Scal}
\DeclareMathOperator{\vol}{vol}

\numberwithin{equation}{section}

\newtheorem{theorem}{Theorem}

\newtheorem{lemma}[theorem]{Lemma}

\newtheorem{corollary}[theorem]{Corollary}

\numberwithin{theorem}{section}

\makeindex

\begin{document}


\title[Exactly prescribing scalar curvature by $C^0$-small metric perturbations]{Exactly prescribing scalar curvature\\
 by $C^0$-small metric perturbations}




\author{A. ~A.~ Mahamat}
\address{ AIMS Senegal, Km 2, Route de Joal, Mbour, Senegal}\email{mahamat.a.assouna@aims-senegal.org \quad \text{and} \quad amahamat@aimsammi.org}

\author{L.~Rifford}
\address{Universit\'e C\^ote d'Azur, CNRS, Labo. J.-A. Dieudonn\'e,  UMR CNRS 7351, Parc Valrose, 06108 Nice Cedex 02, France \& AIMS Senegal, Km 2, Route de Joal, Mbour, Senegal} \email{ludovic.rifford@math.cnrs.fr}

\date{}


\maketitle

\begin{abstract}

We prove that the scalar curvature of a smooth Riemannian metric on a compact connected manifold without boundary of dimension at least three can be decreased by any smooth nonnegative function through an arbitrarily small deformation of the metric in the $C^0$-topology. The proof combines mixed convex integration with perturbation arguments for the conformal scalar curvature equation. Together with Gromov's $C^0$-stability theorem, this yields a characterization of the $C^0$-closure of the set of smooth metrics with prescribed scalar curvature.
\end{abstract}


\section{Introduction}

The problem of prescribing scalar curvature on a given manifold has been extensively studied, notably in the classical works of Kazdan and Warner \cite{kw75}. While their results concern the existence of Riemannian metrics with prescribed scalar curvature, in this paper we investigate the possibility of prescribing scalar curvature by arbitrarily small deformations of a given metric in the $C^0$-topology.
 In \cite{lohkamp99}, Lohkamp established the flexibility of scalar curvature under curvature-decreasing deformations in dimensions greater than or equal to three. Given a smooth compact Riemannian manifold $(M,g)$ of dimension $n\geq 3$, he showed that for every smooth function $k:M\rightarrow(0,+\infty)$ and every $\epsilon>0$, there exists a smooth Riemannian metric $g_\epsilon$ on $M$ satisfying
\[
\scal^g-k-\epsilon<\scal^{g_\epsilon}<\scal^g-k \quad \mbox{and} \quad \|g_\epsilon-g\|_{C^0_g}<\epsilon.
\]

More recently, Aliouane, Rifford and Theilli\`ere \cite{art25} introduced a method of mixed convex integration, specifically designed to solve a class of semilinear second-order partial
differential relations, and used it to provide a new proof of Lohkamp's approximate prescription result. Building on this approach, Wan \cite[Proposition~3.3]{wan26} established a parametrized and localized version of this approximation result, with additional control on the first derivatives of the metrics. Combining this construction with conformal deformations, Wan \cite{wan26} subsequently established the exact prescription of constant scalar curvature by arbitrarily small deformations of the metric in the $C^0$-topology, with uniform $W^{1,\infty}$-bounds on the resulting metrics. More precisely, he showed that every smooth Riemannian metric whose scalar curvature is bounded below by a constant $\kappa\in\R$ can, on a closed manifold, be approximated uniformly by smooth Riemannian metrics whose scalar curvature is identically equal to $\kappa$.

In view of Lohkamp's original result, it is natural to ask whether such an exact prescription remains possible for arbitrary smooth functions lying below the scalar curvature of the initial metric. In the present paper, we provide an affirmative answer to this question on compact manifolds, without requiring the prescribed function to be strictly less than the initial scalar curvature everywhere. Combining the approximation result obtained by mixed convex integration with a conformal correction inspired by Wan's approach, we prove the following theorem.

\begin{theorem}\label{THM1}
Let $(M,g)$ be a smooth compact  and connected Riemannian manifold of dimension $n\geq 3$, then for every smooth function $k: M \rightarrow [0,+\infty)$ and every $\epsilon >0$,
there exists a smooth Riemannian metric $g_{\epsilon}$ on $M$ satisfying 
\[
\scal^{g_{\epsilon}} = \scal^{g} - k \quad \mbox{and} \quad \left\| g_{\epsilon} -g\right\|_{C^0_g} < \epsilon.
\]
\end{theorem}

Combining Theorem~\ref{THM1} with Gromov's $C^0$-limit theorem (see \cite[Section~1.8]{gromov14} and \cite[Theorem~1]{bamler16}), we obtain the following characterization.

\begin{corollary}\label{COR1}
Let $M$ be a smooth, compact and connected manifold without
boundary of dimension $n\geq 3$, and denote by
$\mathcal M^\infty(M)$ the space of smooth Riemannian
metrics on $M$ equipped with the $C^0$-topology.
Then, for every smooth function $f:M\rightarrow\R$, we have
\[
\overline{\left\{h\in\mathcal M^\infty(M):\scal^h=f\right\}}
=
\left\{h\in\mathcal M^\infty(M):\scal^h\geq f\right\}.
\]
\end{corollary}

Corollary~\ref{COR1} shows that the obstruction to exact scalar curvature prescription in the $C^0$-topology provided by Gromov's rigidity theorem is the only one. This characterization also sheds light on the relationship between our result and the classical prescribed scalar curvature problem studied by Kazdan and Warner \cite{kw75}. While their results characterize the smooth functions that can be realized as the scalar curvature of some Riemannian metric on a given manifold, our result characterizes the smooth Riemannian metrics in the $C^0$-closure of the set of metrics realizing a given scalar curvature function.

Theorem~\ref{THM1} strengthens the aforementioned result of Lohkamp, revisited in \cite{art25}, in two respects: it provides an exact rather than an approximate prescription of the scalar curvature and allows the curvature defect $k$ to be merely nonnegative rather than strictly positive. Our result is also closely related to a recent result of Wan \cite{wan26}, who, using the mixed convex
integration construction introduced in \cite{art25}, established that any smooth Riemannian metric whose scalar curvature is bounded below by a constant can be approximated
uniformly by smooth Riemannian metrics whose scalar curvature is exactly equal to that constant, with uniform $W^{1,\infty}$-bounds. Theorem~\ref{THM1} extends this exact prescription result
in the $C^0$-topology to arbitrary smooth functions lying below the scalar curvature of the initial metric, although
our construction does not provide uniform $W^{1,\infty}$-bounds on the approximating metrics.\\

The proof of Theorem~\ref{THM1} relies on four main ingredients,
combining the approximate prescription result established in
\cite{art25} with perturbation arguments for the conformal
scalar curvature equation. Throughout the proof, we denote
by $f$ the prescribed scalar curvature $\scal^g-k$.

The first ingredient is a reduction to the case where
$f$ is strictly less than $\scal^g$. This is achieved by
means of an arbitrarily small conformal perturbation of
the original metric, relying on the unique continuation
property for elliptic operators and the Fredholm alternative.
The particular case where $f$ is identically zero is covered
by Wan's result.

The second ingredient consists in constructing, for every
$t<1$ sufficiently close to $1$, a sequence of smooth
Riemannian metrics $\{g_k^t\}_k$ converging uniformly to
the rescaled metric $g^t:=tg$, whose scalar curvatures
converge uniformly to $f$. This construction follows
from the approximate prescription result established
in \cite{art25}.

The third ingredient is a stability result for the
invertibility of the linear operator
\[
L^{g^t}:=-c_n\Delta^{g^t}-(p_n-1)f,
\]
where
\[
c_n:=\frac{4(n-1)}{n-2}
\quad \mbox{and} \quad
p_n:=\frac{n+2}{n-2}.
\]
More precisely, assuming that $L^{g^t}$ is invertible,
we establish the invertibility of $L^{g_k^t}$ for all
sufficiently large $k$, together with a uniform bound
on their inverses in $L^\infty(M)$. These estimates,
combined with the uniform convergence of the scalar
curvatures of $g_k^t$ to $f$, allow us to solve the
conformal scalar curvature equation by means of the
Banach fixed-point theorem.

The fourth and final ingredient consists in showing that
$L^{g^t}$ is invertible for every $t<1$ sufficiently close
to $1$. This follows from the analytic Fredholm theorem
applied to a suitable holomorphic family of operators.

Combining these four ingredients, we obtain smooth Riemannian
metrics with scalar curvature exactly equal to $f$ and
arbitrarily close to the original metric $g$ in the
$C^0$-topology.

The proof of Theorem~\ref{THM1} is provided in Section~2.

\medskip
\noindent
\textbf{AI disclosure:}
Artificial intelligence tools were used extensively in the development of the main result of this paper, including the exploration of mathematical ideas, the construction and refinement of the proof, and the preparation of the manuscript. The authors take full responsibility for the mathematical content of the paper.

\section{Proof of Theorem \ref{THM1}}

Let $(M,g)$ be a smooth, compact and connected Riemannian manifold without boundary of dimension $n\geq 3$, let $k:M\rightarrow[0,+\infty)$ be a smooth function, and fix $\epsilon>0$. Define the smooth function $f:M\rightarrow\R$ by
\[
f:=\scal^g-k.
\]
If $k\equiv 0$, the conclusion is immediate. If $f\equiv 0$, the conclusion follows from Wan's result (see \cite[Corollary~1.4]{wan26}). Henceforth, we assume that neither $k$ nor $f$ is identically
zero.

Given a smooth Riemannian metric $h$ on $M$ and a smooth function $F:M\rightarrow\R$, we define the linear operator
\begin{eqnarray}\label{operator}
L_F^h:=-c_n\Delta^h-(p_n-1)F \, : \, H^2(M) \, \longrightarrow \, L^2(M),
\end{eqnarray}
where
\[
c_n:=\frac{4(n-1)}{n-2} \quad \mbox{and} \quad p_n:=\frac{n+2}{n-2}.
\]
Since $M$ is compact, the spaces $H^2(M)$ and $L^2(M)$ are independent of the choice of a smooth Riemannian metric on $M$, different metrics inducing equivalent norms on
these spaces. When $F=f$, we simply write $L^h:=L_f^h$.

We first show that we may reduce the proof of Theorem~\ref{THM1} to the case of a strictly positive curvature defect.

\begin{lemma}\label{LEM1}
There exist smooth Riemannian metrics $h$ on $M$, conformal to $g$ and arbitrarily close to $g$ in the $C^\infty$-topology, such that
\[
\scal^h>f \quad \mbox{on } M.
\]
\end{lemma}

\begin{proof}[Proof of Lemma~\ref{LEM1}]
Since $k\not\equiv 0$, there exists a nonempty open subset $U$ of $M$ such that $k>0$ on $\overline{U}$. Consider the elliptic operator
\[
P_g:=L_{\scal^g}^g,
\]
which is self-adjoint in $L^2(g)$. By the unique continuation property for second-order elliptic operators with smooth real coefficients (see \cite[Theorem~17.2.6]{hormander07}), no nonzero element
of $\ker P_g$ can vanish identically on $U$. Consequently, the orthogonal projection of $C_c^\infty(U)$
onto $\ker P_g$ is surjective. Thus, there exists a function
$\psi\in C_c^\infty(U)$ such that
\[
1+\psi\in(\ker P_g)^\perp,
\]
where the orthogonality is considered in $L^2(g)$.
By the Fredholm alternative and elliptic regularity, there
exists a smooth function $w$ on $M$ satisfying
\[
P_gw=1+\psi.
\]
For every sufficiently small $s>0$, consider the conformal
metric
\[
h_s:=(1+sw)^{\frac{4}{n-2}}g.
\]
By the conformal transformation formula, we have
\[
\scal^{h_s}
=\scal^g+sP_gw+O(s^2)
=\scal^g+s(1+\psi)+O(s^2)
\]
uniformly on $M$ as $s\to 0^+$. Therefore,
\[
\scal^{h_s}-f=k+s(1+\psi)+O(s^2).
\]
Since $k$ is nonnegative on $M$ and bounded away from zero
on $\overline U$, and since $\psi$ vanishes outside $U$,
we infer that
\[
\scal^{h_s}>f \quad \mbox{on } M
\]
for every sufficiently small $s>0$.
The conclusion follows from the fact that $h_s$ converges
to $g$ in the $C^\infty$-topology as $s\to 0^+$.
\end{proof}

By Lemma~\ref{LEM1}, up to replacing $g$ by a smooth Riemannian metric arbitrarily close to it in the $C^\infty$-topology and keeping the prescribed function $f$ unchanged, we may assume that
\[
k = \scal^g-f>0 \quad \mbox{on } M.
\]
For every $t\in(0,1]$, consider the rescaled metric
\[
g^t:=tg,
\]
whose scalar curvature is given by
\[
\scal^{g^t}=t^{-1}\scal^g.
\]
The following lemma is a direct consequence of the approximation theorem established in \cite{art25}.

\begin{lemma}\label{LEM2}
There exists $t_0\in(0,1)$ such that, for every
$t\in(t_0,1]$, there exists a sequence of smooth
Riemannian metrics $\{g_k^t\}_k$ on $M$ satisfying
the following properties:
\begin{itemize}
\item[(i)] $\|g_k^t-g^t\|_{C^0_g}\longrightarrow 0$
as $k\to+\infty$.
\item[(ii)] $\|\scal^{g_k^t}-f\|_\infty\longrightarrow 0$
as $k\to+\infty$.
\end{itemize}
\end{lemma}

\begin{proof}[Proof of Lemma~\ref{LEM2}]
Since $\scal^g-f>0$ on $M$ and $M$ is compact, there exists $t_0\in(0,1)$ such that
\[
\scal^{g^t}-f=t^{-1}\scal^g-f>0 \quad \mbox{on } M
\]
for every $t\in(t_0,1]$. The conclusion then follows from \cite{art25}, applied to the metric $g^t$ and the smooth positive function $\scal^{g^t}-f$.
\end{proof}

The next lemma shows that, provided the operator $L^{g^t}$ is invertible, the approximate prescription of the scalar curvature obtained above can be turned into an exact prescription by a small conformal deformation of the metrics $g_k^t$.

\begin{lemma}\label{LEM3}
Let $t \in (t_0,1]$ be fixed and assume that the linear operator $L^{g^t}$ is invertible. Then, for any sequence of smooth Riemannian metrics  $\{g_{k}^t\}_k$  satisfying properties {\rm (i)-(ii)} of Lemma~\ref{LEM2}, there exists, for every sufficiently large $k$, a positive smooth function $u_k$ on $M$ such that
\begin{eqnarray}\label{scal_exact}
\scal^{u_k^{4/(n-2)}g_k^t} = f.
\end{eqnarray}
Furthermore,
\[
\bigl\|u_k^{4/(n-2)}g_k^t-g^t\bigr\|_{C^0_g}
\longrightarrow 0 \quad \mbox{as } k\rightarrow \infty.
\]
\end{lemma}

\begin{proof}[Proof of Lemma~\ref{LEM3}]
Given a positive smooth function $u:M\rightarrow\R$, the scalar curvature of the conformal metric
\[
\tilde g_k^t:=u^{\frac{4}{n-2}}\,g_k^t
\]
is given by the classical conformal transformation formula (see, e.g., \cite{gursky09,kw75})
\[
\scal^{\tilde g_k^t}
=u^{-p_n}\left(-c_n\Delta^{g_k^t}u+\scal^{g_k^t}\,u\right).
\]
Thus, prescribing the scalar curvature $f$ amounts to solving the nonlinear elliptic equation
\begin{eqnarray}\label{EDPconformal}
-c_n\Delta^{g_k^t}u+\scal^{g_k^t}\,u-f\,u^{p_n}=0.
\end{eqnarray}
Setting $u=1+v$, with $v$ small, we see that the above equation is equivalent to
\begin{eqnarray}\label{NonlinearEquation}
L^{g_k^t}v=-e_k(1+v)+fQ(v),
\end{eqnarray}
where
\[
e_k:=\scal^{g_k^t}-f \quad \mbox{and} \quad Q(v):=(1+v)^{p_n}-1-p_nv.
\]

\medskip
\noindent
{\it Step 1: Stability of invertibility.}\\
We claim that there exists a constant $C_0>0$, independent of $k$, such that
\begin{equation}\label{UnifLowerBound}
\bigl\|L^{g_k^t}v\bigr\|_{L^2(g^t)} \geq C_0\|v\|_{L^2(g^t)}
\end{equation}
for every $v\in H^2(M)$ and all sufficiently large $k$.

Suppose by contradiction that, up to extracting a subsequence of $\{g_k^t\}_k$, there exists a sequence $\{v_k\}_k$ in $H^2(M)$ satisfying, after normalization,
\begin{equation}\label{contradictionwk}
\|v_k\|_{L^2(g^t)}=1
\quad \mbox{and} \quad
\bigl\|L^{g_k^t}v_k\bigr\|_{L^2(g^t)}
\xrightarrow[k\to\infty]{}0.
\end{equation}
Multiplying $L^{g_k^t}v_k$ by $v_k$ and integrating by parts, we obtain, since $M$ is compact without boundary,
\[
c_n\int_M\bigl|\nabla^{g_k^t}v_k\bigr|_{g_k^t}^2\, d\vol^{g_k^t} =\int_M\bigl(L^{g_k^t}v_k\bigr)v_k\,d\vol^{g_k^t} +(p_n-1)\int_M fv_k^2\,d\vol^{g_k^t}.
\]
Since $g_k^t$ converges to $g^t$ in the $C^0$-topology, there exists a constant $A\geq 1$, independent of $k$, such that
\begin{eqnarray}\label{L2EQ}
A^{-1}\|w\|_{L^2(g^t)} \leq\|w\|_{L^2(g_k^t)} \leq A\|w\|_{L^2(g^t)}
\end{eqnarray}
for every $w\in L^2(M)$, and
\begin{eqnarray}\label{DirichletEQ}
A^{-1}\int_M\bigl|\nabla^{g^t}w\bigr|_{g^t}^2\,d\vol^{g^t} \leq\int_M\bigl|\nabla^{g_k^t}w\bigr|_{g_k^t}^2\,d\vol^{g_k^t} \leq A\int_M\bigl|\nabla^{g^t}w\bigr|_{g^t}^2\,d\vol^{g^t}
\end{eqnarray}
for every $w\in H^1(M)$.

By the Cauchy--Schwarz inequality, (\ref{L2EQ}) and (\ref{contradictionwk}), we obtain
\begin{eqnarray*}
\left|\int_M\bigl(L^{g_k^t}v_k\bigr)v_k\,d\vol^{g_k^t}\right| &\leq & \bigl\|L^{g_k^t}v_k\bigr\|_{L^2(g_k^t)} \|v_k\|_{L^2(g_k^t)}\\
&\leq & A^2\bigl\|L^{g_k^t}v_k\bigr\|_{L^2(g^t)} \|v_k\|_{L^2(g^t)}\\
&=& A^2\bigl\|L^{g_k^t}v_k\bigr\|_{L^2(g^t)}\xrightarrow[k\to\infty]{}0.
\end{eqnarray*}
Moreover, we have
\[
\left|\int_M fv_k^2\,d\vol^{g_k^t}\right| \leq\|f\|_\infty\|v_k\|_{L^2(g_k^t)}^2 \leq A^2\|f\|_\infty.
\]
Combining these estimates with (\ref{DirichletEQ}), we infer that
\[
\sup_k\int_M\bigl|\nabla^{g^t}v_k\bigr|_{g^t}^2\,d\vol^{g^t} < \infty.
\]
Together with the normalization in (\ref{contradictionwk}), this yields
\begin{eqnarray}\label{v_bounded}
\sup_k\|v_k\|_{H^1(g^t)}<\infty.
\end{eqnarray}

By (\ref{v_bounded}), the reflexivity of $H^1(g^t)$ and the compactness of the embedding $H^1(g^t)\hookrightarrow L^2(g^t)$ (Rellich--Kondrachov theorem, see, e.g., \cite{aubin98,hebey99}),
we may assume, up to extracting a subsequence still denoted by $\{v_k\}_k$, that
\begin{eqnarray}\label{weakstrongconv}
v_k\rightharpoonup v \quad \text{weakly in } H^1(g^t) \quad \mbox{and} \quad v_k\longrightarrow v \quad \text{strongly in } L^2(g^t)
\end{eqnarray}
as $k\to\infty$, for some $v\in H^1(M)$. In particular, by the normalization in (\ref{contradictionwk}), we have
\[
\|v\|_{L^2(g^t)} =\lim_{k\to\infty}\|v_k\|_{L^2(g^t)}=1,
\]
so that $v\neq 0$.

We now pass to the limit in the weak formulation of
\[
L^{g_k^t}v_k=-c_n\Delta^{g_k^t}v_k-(p_n-1)fv_k.
\]
Given $\varphi\in C^\infty(M)$, multiplying the above equation by $\varphi$ and integrating by parts yields
\begin{eqnarray}\label{Ineq17dec}
c_n\int_M\bigl\langle\nabla^{g_k^t}v_k, \nabla^{g_k^t}\varphi\bigr\rangle_{g_k^t}\,d\vol^{g_k^t} -(p_n-1)\int_M fv_k\varphi\,d\vol^{g_k^t} =\int_M\bigl(L^{g_k^t}v_k\bigr)\varphi\,d\vol^{g_k^t}.
\end{eqnarray}
Since $g_k^t$ converges to $g^t$ in the $C^0$-topology, the inverse metrics $(g_k^t)^{-1}$ converge uniformly to $(g^t)^{-1}$ and the density ratios
\[
\rho_k:=\frac{d\vol^{g_k^t}}{d\vol^{g^t}}
\]
converge uniformly to $1$ as $k\to\infty$. Writing
\[
\int_M\bigl\langle\nabla^{g_k^t}v_k, \nabla^{g_k^t}\varphi\bigr\rangle_{g_k^t}\,d\vol^{g_k^t} =\int_M(g_k^t)^{-1}(dv_k,d\varphi)\rho_k\,d\vol^{g^t},
\]
we deduce from the weak convergence of $v_k$ to $v$ in $H^1(g^t)$ and the uniform convergence of $\rho_k(g_k^t)^{-1}$ to $(g^t)^{-1}$ that
\[
\int_M\bigl\langle\nabla^{g_k^t}v_k, \nabla^{g_k^t}\varphi\bigr\rangle_{g_k^t}\,d\vol^{g_k^t} \xrightarrow[k\to\infty]{} \int_M\bigl\langle\nabla^{g^t}v, \nabla^{g^t}\varphi\bigr\rangle_{g^t}\,d\vol^{g^t}.
\]
Moreover, by the strong convergence of $v_k$ to $v$ in $L^2(g^t)$ and the uniform convergence of $\rho_k$ to $1$, we have
\[
\int_M fv_k\varphi\,d\vol^{g_k^t} \xrightarrow[k\to\infty]{} \int_M fv\varphi\,d\vol^{g^t}.
\]
Finally, by the Cauchy--Schwarz inequality, (\ref{L2EQ}) and (\ref{contradictionwk}), we obtain
\begin{eqnarray*}
\left|\int_M\bigl(L^{g_k^t}v_k\bigr)\varphi\,d\vol^{g_k^t}\right| &\leq &\bigl\|L^{g_k^t}v_k\bigr\|_{L^2(g_k^t)} \|\varphi\|_{L^2(g_k^t)}\\
&\leq & A^2\bigl\|L^{g_k^t}v_k\bigr\|_{L^2(g^t)} \|\varphi\|_{L^2(g^t)} \xrightarrow[k\to\infty]{}0.
\end{eqnarray*}
Passing to the limit in (\ref{Ineq17dec}), we obtain
\[
c_n\int_M\bigl\langle\nabla^{g^t}v, \nabla^{g^t}\varphi\bigr\rangle_{g^t}\,d\vol^{g^t} -(p_n-1)\int_M fv\varphi\,d\vol^{g^t}=0
\]
for every $\varphi\in C^\infty(M)$. In other words, $L^{g^t}v$ is the zero distribution on $M$. In order to conclude that $v=0$ by the invertibility of
$L^{g^t}:H^2(M)\longrightarrow L^2(M)$, it remains to show that $v$ belongs to $H^2(M)$. To this end, note that
\[
-c_n\Delta^{g^t}v=(p_n-1)fv
\]
in the sense of distributions. Since $v\in H^1(M)$, $f$ is smooth and $M$ is compact, we have $fv\in L^2(M)$. Thus, $\Delta^{g^t}v\in L^2(M)$ in the sense of
distributions, and elliptic regularity implies that $v\in H^2(M)$. The invertibility of $L^{g^t}$ then implies that $v=0$, contradicting the fact that $\|v\|_{L^2(g^t)}=1$. This establishes (\ref{UnifLowerBound}).

Since $L^{g_k^t}$ is self-adjoint in $L^2(g_k^t)$, it is closed. Consequently, the lower bound (\ref{UnifLowerBound}), together with (\ref{L2EQ}), implies that its range is closed and its kernel is trivial. By self-adjointness, its range is also dense in $L^2(g_k^t)$. Hence $L^{g_k^t}$ is invertible for all sufficiently large $k$.

\medskip
\noindent
{\it Step 2: Uniform bound on the inverse operators.}\\
We claim that there exists a constant $C_1>0$, independent of $k$, such that
\begin{eqnarray}\label{UniformUpperBound}
\bigl\|(L^{g_k^t})^{-1}\varphi\bigr\|_\infty \leq C_1\|\varphi\|_\infty
\end{eqnarray}
for every $\varphi\in L^\infty(M)$ and all sufficiently large $k$.

To this end, we use the local boundedness estimates for uniformly elliptic equations in divergence form. Let $(U,x)$ be a coordinate chart, with
$x=(x^1,\ldots,x^n)$, whose closure is contained in a larger coordinate chart, and set
\[
\mu_k:=\sqrt{\det(g_{k,ab}^t)}.
\]
In local coordinates, the Laplace--Beltrami operator is given by
\[
\Delta^{g_k^t}w =\frac{1}{\mu_k}\partial_a \left(\mu_k(g_k^t)^{ab}\partial_b w\right).
\]
Thus, the equation $L^{g_k^t}w=\varphi$ takes the form
\[
-c_n\partial_a\left(\alpha_k^{ab}\partial_b w\right) +\beta_k w=F_k,
\]
where
\[
\alpha_k^{ab}:=\mu_k(g_k^t)^{ab}, \quad \beta_k:=-(p_n-1)f\mu_k \quad \mbox{and} \quad F_k:=\mu_k\varphi.
\]
Since $g_k^t$ converges uniformly to $g^t$ as $k\to\infty$, there exist constants $\lambda,\Lambda>0$, independent of $k$, such that
\[
\lambda|\xi|^2 \leq\alpha_k^{ab}(x)\xi_a\xi_b \leq\Lambda|\xi|^2
\]
for every $x\in U$, every $\xi\in\R^n$ and every $k$. Moreover, the functions $\beta_k$ are uniformly bounded and there exists a constant $C>0$, independent of $k$, such that
\[
\|F_k\|_{L^\infty(U)}
\leq C\|\varphi\|_{L^\infty(U)}.
\]
Given an open subset $U'$ of $U$ whose closure is contained in $U$, the interior local boundedness estimate for uniformly elliptic equations in divergence form (see \cite[Theorem~8.17]{gt01}) yields
\[
\|w\|_{L^\infty(U')} \leq C\left(\|w\|_{L^2(U)} +\|F_k\|_{L^\infty(U)}\right),
\]
where $C$ depends only on the dimension, the domains $U'$ and $U$, the constants $\lambda$ and $\Lambda$, the constant $c_n$ and the uniform bound on $\beta_k$.

By compactness of $M$, applying the above estimate to a finite collection of coordinate charts and using the equivalence of the local Euclidean norms and the norms associated with
$g^t$, we obtain
\begin{eqnarray}\label{w_upper_bound}
\|w\|_\infty \leq C\left(\|w\|_{L^2(g^t)} +\|L^{g_k^t}w\|_\infty\right)
\end{eqnarray}
for every $w\in H^2(M)$ such that $L^{g_k^t}w\in L^\infty(M)$, with $C$ independent of $k$.

Now, given $\varphi\in L^\infty(M)$, applying (\ref{w_upper_bound}) to $w=(L^{g_k^t})^{-1}\varphi$ and using (\ref{UnifLowerBound}), we obtain
\begin{eqnarray*}
\bigl\|(L^{g_k^t})^{-1}\varphi\bigr\|_\infty &\leq& C\left(\bigl\|(L^{g_k^t})^{-1}\varphi\bigr\|_{L^2(g^t)} +\|\varphi\|_\infty\right)\\
&\leq& C\left(C_0^{-1}\|\varphi\|_{L^2(g^t)} +\|\varphi\|_\infty\right).
\end{eqnarray*}
Since $M$ is compact, we have
\[
\|\varphi\|_{L^2(g^t)} \leq\vol^{g^t}(M)^{1/2}\|\varphi\|_\infty.
\]
We conclude that (\ref{UniformUpperBound}) holds with
\[
C_1:=C\left(C_0^{-1}\vol^{g^t}(M)^{1/2}+1\right).
\]

\medskip
\noindent
{\it Step 3: Application of the Banach fixed-point theorem.}\\
We are now in a position to solve the nonlinear equation (\ref{NonlinearEquation}), or equivalently the fixed-point equation
\[
v=(L^{g_k^t})^{-1}\left(-e_k(1+v)+fQ(v)\right).
\]
Recall that
\[
\|e_k\|_\infty\xrightarrow[k\to\infty]{}0 \quad \mbox{and} \quad Q(0)=Q'(0)=0.
\]
Set
\[
r_k:=2C_1\|e_k\|_\infty
\]
and consider the closed ball
\[
\mathcal B_k:= \left\{v\in L^\infty(M):\|v\|_\infty\leq r_k\right\}.
\]
For every sufficiently large $k$, we have $r_k<1/2$ and the map
\[
T_k(v):=(L^{g_k^t})^{-1}\left(-e_k(1+v)+fQ(v)\right)
\]
is well-defined on $\mathcal B_k$.

Since $Q$ is smooth in a neighborhood of zero and $Q(0)=Q'(0)=0$, there exists a constant $C_2>0$ such that
\[
|Q(s)|\leq C_2s^2 \quad \mbox{and} \quad |Q'(s)|\leq C_2|s|
\]
for every $s\in[-1/2,1/2]$. Consequently, by (\ref{UniformUpperBound}), for every $v\in\mathcal B_k$, we have
\begin{eqnarray*}
\|T_k(v)\|_\infty &\leq& C_1\left(\|e_k\|_\infty(1+r_k) +C_2\|f\|_\infty r_k^2\right)\\
&=& \frac{r_k}{2} \left(1+r_k+2C_1C_2\|f\|_\infty r_k\right)\\
&\leq& r_k
\end{eqnarray*}
for all sufficiently large $k$. Moreover, for every $v,w\in\mathcal B_k$, we have
\[
\|T_k(v)-T_k(w)\|_\infty \leq C_1\left(\|e_k\|_\infty+C_2\|f\|_\infty r_k\right) \|v-w\|_\infty.
\]
Since
\[
C_1\left(\|e_k\|_\infty+C_2\|f\|_\infty r_k\right) \xrightarrow[k\to\infty]{}0,
\]
the map $T_k:\mathcal B_k\longrightarrow\mathcal B_k$ is a contraction for all sufficiently large $k$.

By the Banach fixed-point theorem, there exists a unique $v_k\in\mathcal B_k$ satisfying $T_k(v_k)=v_k$. In particular,
\begin{eqnarray}\label{ConformalFactorBound}
\|v_k\|_\infty\leq 2C_1\|e_k\|_\infty \xrightarrow[k\to\infty]{}0.
\end{eqnarray}
Moreover, since $v_k$ belongs to the range of $(L^{g_k^t})^{-1}$, we have $v_k\in H^2(M)$. Setting $u_k:=1+v_k$, we obtain a solution of
(\ref{EDPconformal}) satisfying
\[
1-r_k\leq u_k\leq 1+r_k \quad \mbox{a.e. on } M.
\]
Since $u_k$ is bounded, equation (\ref{EDPconformal}) implies that $\Delta^{g_k^t}u_k\in L^\infty(M)$. By elliptic regularity, $u_k\in W^{2,q}(M)$ for every
$q\in(1,+\infty)$. In particular, by Sobolev embedding, $u_k$ admits a continuous representative satisfying
\[
u_k\geq 1-r_k>0 \quad \mbox{on } M.
\]
Since $g_k^t$ and $f$ are smooth and $u_k$ is positive, a standard elliptic bootstrapping argument applied to (\ref{EDPconformal}) yields $u_k\in C^\infty(M)$. By the conformal transformation formula, we conclude that
\[
\scal^{u_k^{4/(n-2)}g_k^t}=f.
\]
Furthermore, by (\ref{ConformalFactorBound}), $u_k$ converges uniformly to $1$ as $k\to\infty$. This completes the proof.
\end{proof}

In view of Lemmas~\ref{LEM2} and \ref{LEM3}, it remains to show that the operator $L^{g^t}$ is invertible for values of $t$ arbitrarily close to $1$. The following lemma shows that this is indeed the case for
every $t<1$ sufficiently close to $1$.

\begin{lemma}\label{LEM4}
The set 
\[
\Sigma = \Bigl\{t \in (0,1) \, \vert \, L^{g^t} \mbox{ is non-invertible}\Bigr\}
\]  
is finite. In particular, up to increasing the constant $t_0$ in Lemma~\ref{LEM2}, the operator $L^{g^t}$ is invertible for every $t\in(t_0,1)$.
\end{lemma}

\begin{proof}[Proof of Lemma \ref{LEM4}]
Since $g^t=tg$, we have $\Delta^{g^t}=t^{-1}\Delta^g$. Thus, the invertibility of $L^{g^t}$ is equivalent to that of the operator
\[
A_t:=tL^{g^t}=-c_n\Delta^g-t(p_n-1)f.
\]
Consider the holomorphic family of operators 
\[
A_z = -c_n \Delta^g - z(p_n-1)f : H^2(M; \C) \, \longrightarrow \, L^2(M, \C) \qquad \forall z \in \C.
\]
The operator $-c_n \Delta^g$ is Fredholm of index zero. Moreover, since $M$ is compact, the embedding $H^2(M; \C) \hookrightarrow L^2(M, \C)$ is compact. Since multiplication by $f$ defines a bounded linear operator 
\[
M_f:L^2(M;\C)\longrightarrow L^2(M;\C),
\qquad \varphi\longmapsto f\varphi,
\]
its restriction to $H^2(M;\C)$ is compact as an operator from $H^2(M;\C)$ to $L^2(M;\C)$. Consequently, by the stability of the Fredholm index under compact perturbation,  $A_z$ is Fredholm of index zero for every $z\in \C$. 

We first show that $A_i$ is injective, where $i=\sqrt{-1}$. Let $\varphi\in C^\infty(M, \C)$  be such that
\begin{eqnarray}\label{ASSvarphi}
A_i\varphi = -c_n \Delta^g\varphi - i(p_n-1)f\varphi=0.
\end{eqnarray}
Multiplying (\ref{ASSvarphi}) by $\overline{\varphi}$ and integrating by parts, we obtain
\begin{eqnarray*}
0 = \int_M (A_i\varphi)\bar\varphi d\vol^g  \\
& = & c_n \int_M |\nabla^g \varphi|_g^2 d\vol^g -  i(p_n-1)\int_M f|\varphi|^2 d\vol^g.
\end{eqnarray*}
Taking the real part of the above equality yields
\[
\int_M |\nabla\varphi|_g^2 d\vol^g = 0.
\]
Since $M$ is connected, we infer that $\varphi$ is constant on $M$. Then, since $f\not\equiv 0$, (\ref{ASSvarphi}) implies that $\varphi=0$. Hence, $A_i$ is injective and, being Fredholm of index zero,  it is invertible.

We now apply the analytic Fredholm Theorem. For every $z\in \C$, we have
\[
A_z = A_i + (i-z)(p_n-1)M_f,
\]
so that
\[
A_zA_i^{-1} = I + K(z),
\]
where
\[
K(z):=(i-z)(p_n-1)M_fA_i^{-1}.
\]
Since $A_i^{-1}$ is bounded from $L^2(M;\C)$ to $H^2(M;\C)$ and the restriction of $M_f$ to $H^2(M;\C)$ is compact, the map $z\mapsto K(z)$ is a holomorphic family of compact
operators on $L^2(M;\C)$. Moreover, since $K(i)=0$, the operator $I+K(i)$ is invertible. Therefore, by the analytic Fredholm theorem, the set 
\[
\widetilde{\Sigma}:=
\Bigl\{z\in\C\,\vert\,I+K(z)\text{ is not invertible}\Bigr\}
\]
is discrete in $\C$. Since the invertibility of $A_z$ is equivalent to that of $I+K(z)$, and since for real values of $t$ the
invertibility of $A_t$ is equivalent to that of $L^{g^t}$ on the corresponding real spaces, we have
\[
\Sigma=\widetilde{\Sigma}\cap(0,1).
\]
In particular, since $\widetilde{\Sigma}$ has no accumulation point in $\C$, up to increasing the constant $t_0$ in Lemma~\ref{LEM2}, we may assume that
\[
(t_0,1)\cap\widetilde{\Sigma}=\emptyset.
\]
Hence $L^{g^t}$ is invertible for every $t\in(t_0,1)$, which completes the proof.
\end{proof}

We can now conclude the proof of Theorem~\ref{THM1}. By Lemma~\ref{LEM4}, we may assume that $L^{g^t}$ is invertible for every $t\in(t_0,1)$. Fix $t\in(t_0,1)$ sufficiently close to $1$ so that
\[
\|g^t-g\|_{C^0_g}<\frac{\epsilon}{2}.
\]
By Lemmas~\ref{LEM2} and \ref{LEM3}, there exists a sequence of smooth Riemannian metrics
\[
\tilde g_k^t:=u_k^{\frac{4}{n-2}}g_k^t
\]
satisfying
\[
\scal^{\tilde g_k^t}=f
\]
for all sufficiently large $k$ and such that
\[
\|\tilde g_k^t-g^t\|_{C^0_g} \xrightarrow[k\to\infty]{}0.
\]
Choose $k$ sufficiently large so that
\[
\|\tilde g_k^t-g^t\|_{C^0_g}<\frac{\epsilon}{2}
\]
and set $g_\epsilon:=\tilde g_k^t$. We obtain
\[
\scal^{g_\epsilon}=f \quad \mbox{and} \quad \|g_\epsilon-g\|_{C^0_g} \leq\|\tilde g_k^t-g^t\|_{C^0_g} +\|g^t-g\|_{C^0_g}<\epsilon.
\]
This completes the proof of Theorem~\ref{THM1}.



\addcontentsline{toc}{section}{References}
\begin{thebibliography}{99}	
	
\bibitem{art25}
F.~ Aliouane,  L.~ Rifford, and M.~ Theillière.
\newblock {\em Almost prescribing scalar curvature by mixed convex integration.}
\newblock arXiv preprint arXiv:2505.08384 (2025).

\bibitem{aubin98}
T.~Aubin.
\newblock {\em Some Nonlinear Problems in Riemannian Geometry.}
\newblock Springer Monographs in Mathematics. Springer Nature, 1998.

\bibitem{bamler16}
R.~H. Bamler.
\newblock A Ricci flow proof of a result by Gromov on lower
bounds for scalar curvature.
\newblock {\em Math. Res. Lett.}, 23(2):325--337, 2016.

\bibitem{gt01}
D.~Gilbarg and N.~S. Trudinger.
\newblock {\em Elliptic Partial Differential Equations of Second Order}.
\newblock Classics in Mathematics, Springer-Verlag, Berlin, 2001.

\bibitem{gromov14}
M.~Gromov.
\newblock Dirac and Plateau billiards in domains with corners.
\newblock {\em Cent. Eur. J. Math.}, 12(8):1109--1156, 2014.

\bibitem{gursky09}
M.~J. Gursky.
\newblock PDEs in conformal geometry.
\newblock In {\em Geometric Analysis and PDEs}, Lecture Notes in Mathematics, vol.~1977, pp.~1--33. Springer, Berlin, Heidelberg, 2009.

\bibitem{hebey99}
E.~Hebey.
\newblock {\em Nonlinear Analysis on Manifolds: Sobolev Spaces and Inequalities}.
\newblock Courant Lecture Notes in Mathematics, vol.~5, American Mathematical Society, 1999.

\bibitem{hormander07}
L.~H\"ormander.
\newblock {\em The Analysis of Linear Partial Differential Operators III: Pseudo-Differential Operators}.
\newblock Classics in Mathematics, Springer, Berlin, 2007.

\bibitem{kw75}
J.~Kazdan and F.~Warner.
\newblock Scalar curvature and conformal deformation of Riemannian structure. 
\newblock J. Differential Geometry, 10:113-134 (1975).

\bibitem{lohkamp99}
J. Lohkamp.
\newblock Scalar curvature and hammocks.
\newblock {\em Math. Ann.}, 313(3):385-407 (1999).

\bibitem{wan26}
J.~ Wan.
\newblock {\em Scalar Curvature Flexibility in the Riemannian Burnett Compactness Class.}
\newblock arXiv preprint arXiv:2608.08707 (2026).

\end{thebibliography}
\end{document}